\documentclass{amsart}

\usepackage{amssymb, amsmath, latexsym, a4}
\usepackage[latin1]{inputenc}
\usepackage[all]{xy}
\usepackage{enumitem}

\newtheorem{De}{Definition}

\newtheorem{Th}[De]{Theorem}
\newtheorem{Pro}[De]{Proposition}

\newtheorem*{Ex*}{Examples}
\newtheorem*{Example*}{Example}

\def\cC{{\mathcal{C}}}

\def\1{^{-1}}
\def\id{{\sf id}}

\def\trr{{\triangleright}}

\def\1{^{-1}}

\def\ker{{\sf Ker}}

\def\xasg{{\bf XAugSim }({\sf Gr}) }

\def\sg{{\sf Gr} }
\def\asg{{\bf AugSim }({\sf Gr}) }
\def\ss{{\bf Sim }(\sf S) }

\def\sg{{\bf Sim }({\sf Gr}) }

\def\bu{\bullet}

\begin{document}

	\title{Equivalence between simplicial groups and crossed  augmented simplicial groups }
	\author{Mariam Pirashvili}

	\maketitle

\begin{abstract}
	We introduce the notion of a crossed augmented simplicial group, consisting of an augmented simplicial group equipped with compatible actions of the groups in lower dimensions on those in higher dimensions. We extend the Eilenberg-Mac Lane (\(\overline{W}\))-construction to this setting and show that it induces an equivalence between the category of crossed augmented simplicial groups and the category of simplicial groups. The group structure in each dimension is given by an iterated semidirect product. A quasi-inverse is obtained by taking the kernels of the last face maps, with the crossed actions induced by conjugation.
\end{abstract}

	\section{Introduction}
	It is well known that the geometric realisation of a simplicial group $G_\bu$ is a topological group, and in particular it has a classifying space. Eilenberg and MacLane constructed a simplicial model $\overline{W}_\bu(G_\bu)$ of this classifying space. If $G_\bu$ is an abelian simplicial group, then $\overline{W}_\bu(G_\bu)$ is also an abelian simplicial group, and therefore one can iterate this construction as many times as one wishes. For example, starting with an abelian group $A$ considered as a constant simplicial group, one obtains all  $K(A,n)$ spaces \cite{may}.

However, the simplicial set $\overline{W}_\bu(G_\bu)$ has no simplicial group structure in general.
	 One of the main novelties of this paper is to introduce an additional structure on a simplicial group $G_\bu$, which guarantees the existence of a simplicial group structure on $\overline{W}_\bu(G_\bu)$. Namely, a \emph{crossed simplicial group} is a simplicial group $G_\bu$ 
	 together with actions of the groups $G_k$ on the groups $G_n$ for all $n>k\geq 0$, denoted by 
$a\trr x$, $a\in G_k$, $x\in G_n$, such that the following conditions hold: 

\begin{align*}
	 d_i^n(a\trr x)&=\begin{cases} d_0^n(x), \quad \text{for } \quad k=0=i, \\
a\trr d_i^n(x) \quad \text{for } k <i \leq n,\\
 d_i^k(a)\trr d_i^n(x), \quad \text{for } \quad i \leq k, k\geq1,
          \end{cases}
	 \end{align*}
	 
	 \begin{align*}
	 s_i^n(a \trr x)&=\begin{cases} {s_i^k(a)}\trr s_i^n(x), \quad \text{for } \quad i \leq k,\\
	 a\trr s_i^n(x) \quad \text{for } k <i \leq n.
	 \end{cases}
	 \end{align*}
Here we use the convention that if $a,b\in G_k$, then $a\trr b$ means $aba\1$. This happens when $n=k+1$.

For a crossed simplicial group $G_\bu$, the simplicial set $\overline{W}_\bu(G_\bu)$  has a simplicial group structure and therefore we can form $\overline{W}_\bu\left ( \overline{W}_\bu(G_\bu)\right )$. It follows that  $G_\bu$ has the homotopy type of a double loop space. More on the relationship between the theory of double loop spaces and crossed simplicial groups will be given in a forthcoming paper.

Actually, it would be more convenient to work with augmented simplicial groups instead of simplicial ones. Simplicial groups can be considered as augmented simplicial groups by putting the trivial group in dimension $-1$. We  generalise Eilenberg-MacLane's $\overline{W}$-construction to this setting.

A \emph{crossed augmented simplicial group} is an augmented simplicial group $G_*$ together with actions of $G_k$ on $G_n$ for all $-1\leq k<n$ satisfying certain relations (see Section \ref{CASG}). Our main observation is that if  $G_*$ is a crossed augmented simplicial group, then $\overline{W}_\bu(G_*)$ has a simplicial group structure and the induced functor $\overline{W}_\bu$ from the category of crossed augmented simplicial groups to the category of simplicial groups is an equivalence of categories (see Theorem \ref{ndk}).

\section{Preliminaries on simplicial objects} 
\subsection{Simplicial and augmented simplicial groups}

A \emph{simplicial object} $X_\bu$ in a category $\mathcal{C}$ is a sequence $\{X_n\}_{n \geq 0}$ of objects in $\cC$ together with morphisms (called \emph{face} and \emph{degeneracy} morphisms, respectively)
\[
d_i^{n} : X_{n} \to X_{n-1}, \quad 0 \leq i \leq n,  \quad s_j^n : X_n \to X_{n+1}, \quad 0 \leq j \leq n,
\]
satisfying the simplicial identities \cite{gz}, \cite{may}.

The category of simplicial groups is denoted by $\sg$, while the category of simplicial sets is denoted by $\ss$.

An \emph{augmented simplicial group} is a triple $X_*=(X_\bu,X_{-1},d^0_{0})$, where $X_\bu$ is  a simplicial group, $X_{-1}$ is a group  and $d_{0}^0:X_0\to X_{-1}$ is a group homomorphism  such that $d_{0}^0d_{0}^1=d_{0}^0d_1^1:X_1\to X_{-1}.$ 
The category of augmented simplicial groups  is denoted by $\asg$.

\subsection{The decalage and the functor $\Phi$ }\label{deca}
We have  the forgetful functor $$i^*:\asg\to \sg$$ given by $X_*=(X_\bu,X_{-1},d^0_{0})\mapsto X_\bu.$

We will also need the functor $j^*:\sg\to \asg$, known as decalage. It assigns  the augmented simplicial group $Y_*=j^*(X_\bu)$  to a simplicial group $X_\bu$ by forgetting the last face and degeneracy maps of $X_\bu$ and re-indexing. That is, $Y_n=X_{n+1}$, $n\geq -1$, and $d^n_i:Y_n\to Y_{n-1}$ and $s^n_i:Y_n\to Y_{n+1}$ are equal to $d^{n+1}_i: X_{n+1} \to X_n$ and $s^n_i:X_{n+1} \to X_{n+2}$.

For any simplicial group $X_\bu$, we have an augmented simplicial group $z^*(X_\bu)$ which is the triple $(X_\bu,0,0)$. The functor $z^*:\sg\to \asg$ is a right adjoint to the functor $i^*$.
In particular, we obtain a morphism of augmented simplicial groups
$$\phi_*: j^*X_\bu\to z^*(X_\bu)$$
which is zero in dimension $-1$ and is given by $d_{n+1}^{n+1}:X_{n+1}\to X_n$ in dimension $n\geq 0$.

Define the functor 
$$\Phi_*: \sg\to \asg$$
by $\Phi_*(X_\bu)=\ker (\phi_*)$. 
By construction, $\Phi_*(X_\bu)$ looks as follows:
$$\Phi_*(X_\bu)=
\xymatrix{ \ldots \ar@<2ex>[r] \ar@<-2ex>[r]^{\vdots} & \ker(d^2_2)
	\ar@<1ex>[r]^{d_0}
	\ar@<-1ex>[r]_{d_1} & \ker(d^1_1) \ar[r]^{d_0} & X_0}
$$
where $X_0$ is concentrated in dimension $-1$. 

Thus, for any simplicial group $X_\bu$, we have a short exact sequence of augmented simplicial groups
\begin{equation}\label{spliphi} 0\to \Phi_*(X_\bu) \to j^*(X_\bu)\to z^*(X_\bu)\to 0.\end{equation}

\subsection{An extension of the Eilenberg-MacLane classifying  space functor}
Let $G_*=(G_\bu,G_{-1},d^0_{0})$ be an augmented simplicial group. We define a simplicial set $\overline{W}_\bu(G_*)$ as follows. In dimension $n\geq 0$ it is equal to the cartesian product  $$\overline{W}_n(G_*)=G_{n-1}\times \cdots \times G_0 \times G_{-1}$$
while the face  maps are given by
$$d_i(g_{n-1},\cdots, g_0,g_{-1})=\begin{cases} (d_0g_{n-1},\cdots, d_0g_1, (d_0g_0)g_{-1}),  i=0\\
	(d_i g_{n-1},\cdots, (d_ig_i)g_{i-1},\cdots ,g_{-1}),   0<i<n\\
	(g_{n-2},\cdots,  g_0,g_{-1}),  i=n
\end{cases} $$
The degeneracy maps are defined by
$$ s_i(g_{n-1},\cdots g_0,g_{-1})=(s_i g_{n-1},\cdots, s_ig_i,1, g_{i-1},\cdots, g_{-1}).$$

One readily checks that $\overline{W}_\bu(G_*)$ is a simplicial set. When $G_{-1}=1$, we recover the Eilenberg-MacLane construction (see \cite[p.87] {may}). Thus, we obtain the functor
$$\overline{W}_\bu:\asg\to \ss$$


\section{Simplicial groups and  crossed augmented simplicial groups}
\subsection{Crossed augmented simplicial groups}\label{CASG}
Now we introduce a new notion. In what follows, for  a group $K$ and  elements  $a,b\in K$, we denote   $aba^{-1}$ by $a\trr b$. To simplify the notation we write $(a_n,a_{n-1} , \cdots , a_1) \trr b$
 instead of  $$(a_n\trr (a_{n-1}  \trr (\cdots \trr (a_1 \trr b)\cdots )$$

A \emph{crossed augmented simplicial group} is an augmented simplicial group $G_*=(G_\bu, G_{-1}, d_0)$ together with actions of the group $G_k$ on the group $G_n$ by automorphisms for all $n>k\geq -1$. For $a\in G_k$ and $x\in G_n$, we denote the result of the action by $a\trr x$. One requires that the following \emph{crossed identities} hold
	
	\begin{align*}
	d_i(a\trr x)&=\begin{cases} d_i(a)\trr d_i(x), \quad \text{for } \quad i \leq k,\\
	a\trr d_i(x) \quad \text{for } k <i \leq n,
	\end{cases}
	\end{align*}
	
	\begin{align*}
	s_i(a\trr x)&=\begin{cases} s_i(a)\trr s_i(x), \quad \text{for } \quad i \leq k,\\
	a\trr s_i(x) \quad \text{for } k <i \leq n.
	\end{cases}
	\end{align*}

	We let  $\xasg$ be the category of crossed augmented simplicial groups.

\subsection{$\overline{W}_\bu$ as a functor $\xasg\to \sg$}
This is based on the following key result.

\begin{Pro}\label{gamdidrebuli} Let $G_*$ be a crossed augmented simplicial group. Then $\overline{W}_\bu(G_*)$ has a simplicial group structure, where the multiplication in the set
	$$\overline{W}_n(G_*)=G_{n-1}\times \cdots \times\ G_0\times G_{-1}$$
	is defined by
\begin{multline*} (x_{n-1}, \cdots, x_0,x_{-1}) (y_{n-1}, \cdots, y_0,y_{-1})=\\
\left ( x_{n-1} (x_{n-2},\cdots, x_{-1})\trr y_{n-1}, \cdots ,x_0 (x_{-1}\trr y_0), x_{-1}y_{-1} \right). \end{multline*}
Alternatively, if $ {\bf x}=(x_{n-1},\dots,x_0,x_{-1})$ and ${\bf y}=(y_{n-1},\dots,y_0,y_{-1})$ are elements in 
$\overline{W}_n(G_*)$, then $${\bf xy=z}=(z_{n-1},\dots,z_0,z_{-1}),$$ where
$z_{-1}=x_{-1}y_{-1}$
and $$
z_r=x_r\bigl((x_{r-1},\dots,x_{-1})\trr y_r\bigr),
\quad (0\le r\le n-1).
$$
 
\end{Pro}
\begin{proof} The fact that the multiplication gives  a  group structure on $\overline{W}_n(G_*)$ can be easily checked by induction. In fact, $\overline{W}_0(G_*)=G_{-1}$ is a group, so we can assume that $\overline{W}_{n-1}(G_*)$ is a group. Next, the iterated action defines an action of the group $\overline{W}_{n-1}(G_*)$ on the group $G_{m-1}$, and $\overline{W}_n(G_*)$ coincides with the semidirect product $G_{n-1}\rtimes \overline{W}_{n-1}(G_*)$. Hence $\overline{W}_n(G_*)$ is a group.

We have to prove that the face and degeneracy maps of $\overline{W}_\bullet(G_*)$ are group homomorphisms.  This is obvious for the last face map $d^n_n$. To check the other structural maps, we will need the following facts, which are direct consequences of the crossed identities.

If $r\geq 0$, then
\begin{equation}\label{nul} d_0\bigl((x_{r-1},\dots,x_{-1})\trr y_r\bigr)
=
(d_0 x_{r-1},\dots,(d_0 x_0,x_{-1})\trr d_0(y_r), 
\end{equation}
If $r\geq i>0$, then
\begin{equation}\label{pirv} d_i\bigl((x_{r-1},\dots,x_{-1})\trr y_r\bigr)
=
(d_i x_{r-1},\dots,(d_i x_i)x_{i-1},\dots,x_{-1})\trr d_i(y_r), 
\end{equation}
If $r\geq i+1$, then
\begin{equation}\label{meore}
s_i\bigl((x_{r-1},\dots,x_{-1})\trr y_r\bigr)=
(s_ix_{r-1},\dots,s_ix_i,1,x_{i-1},\dots,x_{-1})\trr s_i(y_r). 
\end{equation}

In what follows, $\bf x, y, z=xy$ denote the same data as in the proposition. We call the element $x_i$, $-1\leq i\leq n-1$, the $i$-th coordinate of $\bf x$.

\emph{The face map $d_0$}. We have 
$$ d_0({\bf x})=(d_0x_{n-1},\cdots, d_0x_1, (d_0x_0)x_{-1})$$
 and similarly for $d_0({\bf y}) $ and $d_0({\bf z})$. We set ${\bf u}=d_0({\bf x})d_0({\bf y})$.  We have to prove that $d_0({\bf z})={\bf u}$. For the $(-1)$-th coordinate, this equality reads
$$d_0x_0d_0(x_{-1}\trr y_0)x_{-1}y_{-1}=(d_0x_0)x_{-1}\cdot (d_0y_0)y_{-1})$$
which is a consequence of the identity $d_0(x_{-1}\trr y_0)=x_{-1} d_0(y_0)x_{-1}^{-1}$. Take $r$ such that $n\geq r\geq 0$. Then, in the $r$-th coordinate, the same equality follows from the identity (\ref{nul}).

\emph{The face map $d_i$, $0<i<n$}. We have 
$$ d_i({\bf x})=(d_ix_{n-1},\cdots, (d_ix_i)x_{i-1}, \cdots, x_{-1})$$
 and similarly for $d_0({\bf y}) $ and $d_0({\bf z})$. We set ${\bf v}=d_i({\bf x})d_i({\bf y})$.  We have to prove that $d_i({\bf z})={\bf v}$. In the $r$-th coordinate, this is exactly the identity (\ref{meore}).

\emph{Degeneracies.}
  Fix $0\le i\le n$. By definition,
$$
s_i({\bf x})=
(s_ix_{n-1},\dots,s_ix_i,1,x_{i-1},\dots,x_{-1}),
$$
and similarly for $s_i({\bf y}) $ and $s_i({\bf z})$. We set ${\bf w}=s_i({\bf x})s_i({\bf y})$.  We have to prove that $s_i({\bf z})={\bf w}$. The fact that these coincide in coordinates $-1,\cdots, i$ is immediate, while in coordinates $r\geq i+1$, it is a consequence of the identity (\ref{meore}).
\end{proof}
\subsection{$\Phi$ as a functor $\sg\to \xasg$}
 Let $X_\bu$ be a simplicial group. Recall that the $n$-th component of the augmented simplicial object $\Phi_*(X_\bu)$ is defined by $$\Phi_n(X_\bu)=\ker (d^{n+1}_{n+1}:X_{n+1}\to X_n)$$
 
 Assume $-1\leq k<n$. Take elements $a\in \Phi_k(X_\bu)\subset X_{k+1}$  and $x\in \Phi_n(X_\bu)\subset X_{n+1}$. 
 For simplicity, we write $\tilde{a}$ for the element $s^{n-1}_{n-1}\cdots s^k_k(a) \in X_n$. We put
 $$a\trr x:=\tilde{a}x\tilde{a}^{-1}$$
 By a straightforward computation, we see that in this way we obtain a crossed augmented simplicial group structure on $\Phi_*(X_\bu)$.  By abuse of notation, we use $\Phi_*$ for the resulting functor
 $$\Phi_*:\sg\to \xasg$$
 
On the other hand, for any crossed augmented simplicial group $G_*$, we constructed the simplicial group  $\overline{W}_\bu(G_*)$ (see Proposition \ref{gamdidrebuli}). Thus, we also have the functor $\overline{W}_\bu: \xasg\to \sg.$ 

\begin{Th} \label{ndk}The functors 
	$$\Phi_*:\sg\to \xasg$$  and $$ \overline{W}_\bu : \xasg\to \sg$$
	determine mutually quasi-inverse equivalences of categories.  
\end{Th}

\begin{proof}  	Take a crossed augmented simplicial group $Y_*=(Y_\bu,Y_{-1},d^0_{0})$.  Denote  $\overline{W}_\bu(Y)$ by $X_\bu$. It follows from the definition of $\overline{W}_\bu$ that    $X_n= Y_{n-1}\times \cdots \times Y_0\times Y_{-1}$ as sets and $$\Phi_n(X_\bu)=\ker (d^{n+1}_{n+1}: X_{n+1}\to X_{n})=Y_n$$
Thus $\Phi\circ \overline{W}_\bu\cong \id.$ 	
	
It remains to show that $\overline{W}_\bu\circ \Phi\cong \id$. Recall that  we have a short exact sequence of augmented simplicial objects
$$ 0\to \Phi_*(X_\bu) \to j^*(X_\bu)\to z^*(X_\bu)\to 0.$$
	Observe that it is even split in every dimension $n$. In fact, for $n\geq 0$, the map $s_n:X_n\to X_{n+1}$ defines such a splitting.

		 Denote by $Y_*$ the augmented simplicial group $\Phi_*(X_\bu)$. The split exact sequence shows that 
		$X_0=Y_{-1}$
	 and $X_n$ is isomorphic to the  semidirect product  $Y_{n-1} \rtimes s_{n-1}X_{n-1}$. An easy induction implies that $X_n\cong \overline{W}_\bu (Y_*)$.

	\end{proof}
In the abelian group case, Theorem \ref{ndk}  implies that the category of augmented simplicial
abelian groups and the category of simplicial groups are equivalent. This fact is a
trivial consequence of the famous Dold-Kan equivalence. However, the latter fact can also be proved from the former one (we leave this fact as an exercise), and hence our Theorem 7 can
be thought of as a nonabelian version of the Dold-Kan theorem. For another version of the
nonabelian Dold-Kan theorem, see \cite{cc}.

\end{document}